\documentclass[12pt]{amsart}
\usepackage[T1]{fontenc}
\usepackage{lmodern}
\usepackage{amsmath,amssymb,mathtools}
\usepackage[a4paper,left=25mm,right=25mm,top=24mm,bottom=25mm,headheight=14pt]{geometry}
\usepackage{microtype}
\usepackage{enumitem}
\usepackage{tikz}
\usepackage{hyperref}
\hypersetup{colorlinks=true,linkcolor=blue,citecolor=blue,urlcolor=blue,
  pdftitle={EL-shellability and Lusztig K-classes},
  pdfauthor={Zhuowei Lin, Jiaji Liu, Sophie C.C. Sun},
  pdfsubject={Coface coefficients for Bruhat interval posets}}
\setlist[enumerate]{label=\textup{(\arabic*)},leftmargin=2.1em,itemsep=3pt,topsep=5pt}
\allowdisplaybreaks[2]
\numberwithin{equation}{section}

\newtheorem{theorem}{Theorem}[section]
\newtheorem{lemma}[theorem]{Lemma}
\newtheorem{proposition}[theorem]{Proposition}
\newtheorem{corollary}[theorem]{Corollary}
\theoremstyle{definition}
\newtheorem{definition}[theorem]{Definition}
\newtheorem*{example}{Example}
\theoremstyle{remark}
\newtheorem{remark}[theorem]{Remark}

\newcommand{\hzero}{\widehat 0}
\newcommand{\hone}{\widehat 1}
\newcommand{\supp}{\operatorname{supp}}
\newcommand{\rk}{\operatorname{rk}}
\newcommand{\op}{\mathrm{op}}
\newcommand{\cov}{\lessdot}
\newcommand{\dcov}{\gtrdot}
\newcommand{\D}{D_v}
\newcommand{\Pint}{\mathcal I(W)}
\newcommand{\Pk}{P_{v,C}}
\newcommand{\Phat}{\widehat P_{v,C}}
\newcommand{\TR}{T_R(v)}
\title[EL-shellability and Lusztig K-classes]
{EL-shellability and Lusztig $K$-classes}
\author[Z. Lin]{Zhuowei Lin}
\address{Center for Combinatorics, Nankai University, Tianjin, China}
\email{zwlin0825@163.com}

\author[J. Liu]{Jiaji Liu}
\address{Center for Combinatorics, Nankai University, Tianjin, China}
\email{1120240006@mail.nankai.edu.cn}

\author[S. C. C. Sun]{Sophie C.C. Sun}
\address{Tianjin University of Finance and Economics, Tianjin, China}
\email{sophiesun@tjufe.edu.cn}


\begin{document}
\begin{abstract}
For $v$ in a finite Weyl group, let $P_v$ be the inclusion poset of
Bruhat intervals $[a,b]$ with $b\leq a*v$, where $*$ denotes the
Demazure product. For each connected component $P$ of $P_v$, we
construct a downward EL-labeling of $P\sqcup\{\hzero,\hone\}$.
We use these labelings to prove a conjecture of Knutson, Sanchez,
and Sherman-Bennett on the normalized coface coefficients.
These coefficients vanish on exterior faces and equal $(-1)^k$ on
interior faces of codimension~$k$. This gives an explicit $K$-class
formula for regular semisimple Lusztig varieties.
\end{abstract}
\maketitle
\enlargethispage{2pt}

\section{Introduction}

Knutson, Sanchez, and Sherman-Bennett \cite{KSS} gave a formula for
the $K$-class of a regular semisimple Lusztig variety. The terms
in their formula are indexed by the faces of a cell complex. We prove their conjecture
\cite[Conjecture~2.14]{KSS} that the coefficient of each face
depends only on its codimension and on whether it lies on the boundary.

Let $W$ be a finite Weyl group with Bruhat order $\leq$, length
function $\ell$, and Demazure product $*$. Fix $v\in W$. The corresponding face poset is the set of
Bruhat intervals
\[
 P_v=\{[a,b]:a\leq b\leq a*v\},
\]
ordered by inclusion. Write $F\preceq H$ for $F\subseteq H$.
The dimension of $[a,b]$ is $\ell(b)-\ell(a)$, and the maximal
faces, or \emph{facets}, all have dimension $d=\ell(v)$.

The \emph{normalized coface coefficients} are defined recursively
\cite[Section~2.3]{KSS}. For each face $F$, the coefficients of all
faces containing $F$, including $F$ itself, sum to~$1$. Thus
\[
 \sum_{H\succeq F}\widetilde\mu_{P_v}(H)=1
 \qquad\text{for every }F\in P_v.
\]
Each facet has coefficient~$1$. A face of codimension one, called
a \emph{ridge}, lies in one or two facets \cite[Lemma~2.13]{KSS}.
A ridge in a single facet therefore has coefficient $1-1=0$,
whereas a ridge shared by two facets has coefficient $1-2=-1$.

Following \cite[Section~2.4]{KSS}, we call a face \emph{exterior}
if it is contained in a ridge belonging to just one facet, and
\emph{interior} otherwise. When $d=0$, all faces are interior.
The conjecture asserts that in every codimension~$k$ the
coefficient is zero on exterior faces and $(-1)^k$ on interior faces.
For Coxeter elements, this formula follows from
the polyhedral subdivision of the $W$-permutahedron in
\cite[Section~2.4 and Theorem~4.4]{KSS}.

As observed in \cite[Remark~2.16]{KSS}, $P_v$ is the face poset of
a regular CW subcomplex of the totally nonnegative flag variety.
Following the authors' suggestion, we prove shellability one
connected component at a time. By Bj\"orner's criterion
\cite{Bjorner}, it suffices to give an EL-labeling after adjoining
a least and a greatest element to each component.

Dyer \cite{Dyer} used reflection orders to construct EL-labelings
of Bruhat intervals. Williams \cite{Williams} extended this approach
to the cell poset of the totally nonnegative flag variety. We retain
her labels below the facets. The question is how to label the edges
from the new greatest element to the facets of each component.

\subsection*{Main results}

The facets of $P_v$ are the intervals
\begin{equation*}
 F_y=[y,yv],
 \qquad
 y\in\D:=\{y\in W:\ell(yv)=\ell(y)+\ell(v)\}.
\end{equation*}
A \emph{ridge below $F_y$} is a face covered by $F_y$.
Let $J=\supp(v)$ be the set of simple reflections occurring in a
reduced expression for $v$, and let $W_J=\langle J\rangle$.
For a coset $C\in W/W_J$, let
\[
 \Pk=\{[a,b]\in P_v:a,b\in C\},
 \qquad
 \Phat=\Pk\sqcup\{\hzero,\hone\},
\]
where $\hzero$ and $\hone$ are new least and greatest elements.
The subposets $\Pk$ are precisely the connected components of $P_v$,
as we will see in Section~\ref{sec:global}.

\begin{theorem}\label{thm:EL}
For each $C\in W/W_J$, $\Phat$ admits a downward EL-labeling
\textup{(}Definition~\ref{el-shel}\textup{)}. Equivalently, its
dual $\Phat^{\op}$ admits an upward EL-labeling.
\end{theorem}

For $d>0$, we show in Proposition~\ref{prop:boundary} that the
boundary of the order complex $\Delta(P_v)$ consists precisely
of the chains of exterior faces. This yields the following formula
for the coface coefficients.

\begin{corollary}[{\cite[Conjecture~2.14]{KSS}}]\label{cor:coface}
For $[a,b]\in P_v$,
\begin{equation*}
 \widetilde\mu_{P_v}([a,b])=
 \begin{cases}
 (-1)^{d-\ell(b)+\ell(a)},&[a,b]\text{ is interior},\\
 0,&[a,b]\text{ is exterior}.
 \end{cases}
\end{equation*}
\end{corollary}

We order the facets $F_y$ by a linear extension of Bruhat order on
their indices. Fix a face $G$ and list the facets containing it in
this order. Each facet after the first shares a ridge containing
$G$ with an earlier one
(Proposition~\ref{prop:old}). In Section~\ref{sec:global} we use the
reflection labels of these ridges to force the increasing chain from
$\hone$ to $G$ through the first such facet. In Section~\ref{sec:topology}
we identify the boundary cells and apply Stanley's formula for the
M\"obius function to prove Corollary~\ref{cor:coface}.

\subsection*{\texorpdfstring{$K$}{K}-classes of Lusztig varieties}

Let $G$ be a connected complex semisimple group with opposite Borel
subgroups $B$ and $B^-$ and Weyl group $W$. For $y\leq z$, let
$X_y^z=\overline{B^-yB/B}\cap\overline{BzB/B}$ be the Richardson
variety. For $w\in W$ and regular semisimple $g\in G$, the Lusztig variety is
$\mathcal Y_w(g)=\{hB\in G/B:h^{-1}gh\in\overline{BwB}\}$
\cite[Definition~2.7]{BHL}.

In their study of embedded degenerations of Lusztig varieties,
Knutson, Sanchez, and Sherman-Bennett \cite{KSS} considered the
reduced union
\[
 \mathcal X_w=\bigcup_{u\in D_{w^{-1}}} X_u^{uw^{-1}}.
\]
Their indexing poset is $\mathcal P(w)=P_{w^{-1}}$
\cite[Lemma~2.17]{KSS}. Writing $[Z]=[\mathcal O_Z]$, we obtain
from \cite[Theorems~A(2) and~2.10(3)]{KSS}
\[
 [\mathcal Y_w(g)]=[\mathcal X_w]
 =\sum_{[y,z]\in\mathcal P(w)}
 \widetilde\mu_{\mathcal P(w)}([y,z])[X_y^z]
 \qquad\text{in }K_0(G/B).
\]
Taking $v=w^{-1}$ in Corollary~\ref{cor:coface} gives the following
expansion.

\begin{corollary}\label{cor:K}
For every $w\in W$ and every regular semisimple $g\in G$,
\begin{equation*}
 [\mathcal Y_w(g)]
 =[\mathcal X_w]
 =\sum_{\substack{[y,z]\in\mathcal P(w)\\
                   [y,z]\text{ interior}}}
 (-1)^{\ell(w)-\ell(z)+\ell(y)}[X_y^z]
 \qquad\text{in }K_0(G/B).
\end{equation*}
\end{corollary}

\begin{remark}
We follow the normalization of \cite[Section~2.3]{KSS}, so each facet
has coefficient~$1$. Corollary~\ref{cor:K} agrees in sign with the
first display of \cite[Conjecture~2.14]{KSS}. With this normalization,
$\widetilde\mu_P(F)=-\mu_{\widehat P}(F,\hone)$. This accounts for
the sign differences in footnote~8, the second display of
Conjecture~2.14, and Proposition~2.15 of \cite[version~1]{KSS}.
\end{remark}

\section{Preliminaries}\label{sec:inputs}

A downward cover in $P_v$ raises the left endpoint or lowers the
right endpoint by one step in Bruhat order. We shall use reflection
labels in both directions.

\subsection{Posets and simplicial complexes}
In a finite poset $Q$, write $x\cov y$ or $y\dcov x$ if $y$
\emph{covers} $x$, that is, if $x<y$ and no element lies strictly
between them. A chain is \emph{saturated} if consecutive elements
are related by a cover. A \emph{linear extension} is a total order
on $Q$ that respects the given order. A \emph{lower ideal}
$E\subseteq Q$ contains every $z\leq x$ whenever $x\in E$.

If $Q$ is bounded, write $\hzero$ and $\hone$ for its least and
greatest elements. We call $Q$ \emph{graded} if it admits a rank
function satisfying $\rk(\hzero)=0$ and $\rk(y)=\rk(x)+1$ whenever
$x\cov y$. A graded poset is \emph{thin} if each interval of rank
two has exactly two intermediate elements.

The M\"obius function of $Q$ is given recursively by
\[
 \mu_Q(y,y)=1,\qquad
 \sum_{x\leq z\leq y}\mu_Q(z,y)=0\quad(x<y).
\]

The maximal simplices of a finite simplicial complex $K$ are its
\emph{facets}. If they all have the same dimension, $K$ is
\emph{pure} and we call its codimension-one simplices \emph{panels}.
A panel is \emph{exposed} if it lies in just one facet.
If $K$ triangulates a piecewise linear (PL) manifold, its boundary
subcomplex is generated by the exposed panels.

The simplices of the \emph{order complex} $\Delta(Q)$ are the chains
in $Q$. Thus a facet of $\Delta(P_v)$ is a maximal chain in $P_v$,
whereas a facet of $P_v$ is a maximal element \cite{KSS}.

\subsection{Weyl groups and Bruhat order}\label{subsec:weyl}
Let $(W,S)$ be a finite Weyl group, with notation as in
Bj\"orner and Brenti \cite{BB}. A shortest expression for $w$ in
the simple reflections $S$ is \emph{reduced} and has length $\ell(w)$.
Fix a reduced expression for $y$. By the subword property, $x\leq y$
in Bruhat order if and only if some subword is a reduced expression
for $x$. We have $x\cov y$ if and only if $x<y$ and
$\ell(y)=\ell(x)+1$.

The \emph{support} $\supp(w)$ is the set of simple reflections in
any reduced expression for $w$. A \emph{right descent} of $w$ is
an $s\in S$ with $\ell(ws)<\ell(w)$.

For $s\in S$ put $x*s=\max(x,xs)$ and $d_s(x)=\min(x,xs)$,
where the maximum and minimum are taken in Bruhat order. The Demazure product
is given by $x*e=x$ and $x*y=x*s_1*\cdots*s_m$ for any reduced
expression $y=s_1\cdots s_m$. The product is independent of this
choice and is associative \cite[Section~2.4]{KSS}. It preserves
Bruhat order in each variable \cite[Section~2.1, (1) and (4)]{HeLam}.
We use the subword and lifting properties in the forms given
in \cite[Section~2.2]{BB}.

\subsection{Parabolic subgroups and generalized quotients}
\label{subsec:parabolic}
For $J\subseteq S$, let $W_J=\langle J\rangle$ be the standard
parabolic subgroup. The minimal representatives of the cosets
in $W/W_J$ form the set
\[
 W^J=\{k\in W:\ell(ks)>\ell(k)\text{ for every }s\in J\}.
\]
Each $x\in W$ factors uniquely as $x=ku$ with $k\in W^J$,
$u\in W_J$, and $\ell(x)=\ell(k)+\ell(u)$. The \emph{parabolic
projection} $\pi_J:x\mapsto k$ preserves Bruhat order, and $k$
is the least element of $kW_J$ \cite[Sections~2.4--2.5]{BB}.

For a subset $V\subseteq W$, Bj\"orner and Wachs \cite{BW}
define the \emph{generalized quotient}
\[
 W/V=\{x\in W:\ell(xu)=\ell(x)+\ell(u)\text{ for every }u\in V\}.
\]
For $V=W_J$, the generalized quotient is $W^J$, the set of
minimal-length representatives of the cosets in $W/W_J$.
\begin{proposition}[{\cite[Corollary~3.5]{BW}}]
\label{prop:quotient-chains}
If $x,y\in W/V$ and $x<y$, then some saturated Bruhat chain
from $x$ to $y$ lies entirely in $W/V$.
\end{proposition}

\subsection{Shellability and EL-labelings}
A pure simplicial complex of positive dimension is \emph{shellable}
if its facets can be ordered as $\sigma_1,\ldots,\sigma_m$ so that,
for every $i>1$, the intersection of $\sigma_i$ with the subcomplex
generated by $\sigma_1,\ldots,\sigma_{i-1}$ is nonempty and pure of
codimension one in $\sigma_i$. We regard pure complexes of dimension
at most zero as shellable.

Unless otherwise specified, we read edge labels from top to bottom
and compare the resulting sequences lexicographically. A saturated
chain is called \emph{increasing} if its labels are weakly increasing
in the direction of traversal.

\begin{samepage}
\begin{definition}[EL-shellable]\label{el-shel}
A bounded poset $Q$ is \emph{EL-shellable} if one can label its
downward covers by elements of a totally ordered set so that the
following hold in each interval $[x,y]$.
\begin{enumerate}[label=(\roman*)]
\item There is a unique saturated chain from $y$ down to $x$ whose
labels are weakly increasing.
\item This chain is lexicographically first among all saturated
chains from $y$ to $x$.
\end{enumerate}
We call such a labeling a \emph{downward EL-labeling}, or simply an \emph{EL-labeling}.
\end{definition}
\end{samepage}

Since a poset and its dual have the same order complex, we obtain
the following theorem by applying the usual upward criterion to the dual.
\begin{theorem}[{\cite[Theorem~2.3]{Bjorner},
\cite[Theorem~5.8 and Remark~5.14]{BW96}}]
\label{thm:lexicographic-shelling}
Let $Q$ be a finite bounded graded poset admitting an EL-labeling.
Then $\Delta(Q\setminus\{\hzero,\hone\})$ is shellable.
\end{theorem}

We write $|K|$ for the geometric realization of a simplicial complex $K$.

\begin{lemma}[{\cite[Fact~A2.4.3(i),(ii)]{BB}}]\label{lem:classical}
Let $K$ be a finite pure shellable simplicial complex of dimension
$n\geq1$. If each panel belongs to at most two facets, then $|K|$
is a PL $n$-ball or a PL $n$-sphere.
\end{lemma}

\subsection{Reflection orders}\label{subsec:reflection-orders}
The reflections in $W$ and the right inversions of $w$ form the sets
\[
 T=\{x s x^{-1}:x\in W,\ s\in S\},
 \qquad T_R(w)=\{t\in T:\ell(wt)<\ell(w)\}.
\]
Fix a reduced expression $w_0=s_1\cdots s_N$ for the longest element
of $W$ and put
\[
 t_i=(s_1\cdots s_{i-1})s_i(s_1\cdots s_{i-1})^{-1}
 \qquad(1\leq i\leq N).
\]
Each reflection occurs exactly once in this list. As the reduced
expression for $w_0$ varies, the orders $t_1\prec\cdots\prec t_N$
give precisely the \emph{reflection orders} on $T$
\cite[Proposition~(2.13)]{Dyer}.

\begin{lemma}\label{lem:cut}
There exists a reflection order $\prec$ on $T$ in which every
reflection outside $\TR$ precedes every reflection in $\TR$.
\end{lemma}

\begin{proof}
In Dyer's notation, $\TR=N(v^{-1})$ is an initial segment of some
reflection order \cite[Lemma~(2.11)]{Dyer}. We take the reverse of
this order, which is again a reflection order \cite[Remark~(2.4)(i)]{Dyer}.
\end{proof}

\begin{proposition}
\label{prop:bruhat-chains}
Fix a reflection order $\prec$ on $T$ and label each downward
cover $y\dcov x$ by $y^{-1}x$. In each Bruhat interval, a unique
maximal chain has weakly increasing labels read downwards, and it
is lexicographically first. The same holds upwards with labels
$x^{-1}y$ on covers $x\cov y$.
\end{proposition}

\begin{proof}
Dyer \cite[Proposition~(4.3)]{Dyer} proved the downward assertion.
The upward case follows since $w_0$ reverses Bruhat order by
left multiplication and $(w_0x)^{-1}(w_0y)=x^{-1}y$.
\end{proof}

\subsection{The poset of Bruhat intervals}
Let $\Pint$ be the poset of nonempty Bruhat intervals under
containment. Adjoin $\hzero$ to obtain $\widehat{\mathcal I}(W)$
with rank function
\[
 \rk(\hzero)=0,\qquad
 \rk([a,b])=\ell(b)-\ell(a)+1.
\]

\begin{proposition}[{\cite[Theorem~1.1 and Remark~4.8]{Williams}}]
\label{prop:interval-thin}
$\widehat{\mathcal I}(W)$ is thin.
\end{proposition}

\section{A characterization of old faces}\label{sec:old}
Fix a linear extension of Bruhat order on $\D$ and list the facets
$F_y$ in that order. A face below $F_y$ is \emph{old} if it also
lies below an earlier facet. To show that the maximal old faces are
ridges of $F_y$, we first find the earliest facet containing a given
face $[a,b]$. Its index depends only on the right endpoint $b$.

Recall that $d_s(x)=\min(x,xs)$. Set $r_e=\mathrm{id}$.
For a reduced expression $v=s_1\cdots s_d$ with $d>0$, define
\begin{equation*}
 r_v(b)=d_{s_1}\bigl(d_{s_2}(\cdots d_{s_d}(b)\cdots)\bigr).
\end{equation*}

\begin{lemma}[{\cite[Section~2.1, (3), (5) and (6)]{HeLam},
\cite[Appendix]{HeLu}}]\label{lem:adjunction}
For all $a,b\in W$, we have
\begin{equation}\label{eq:adjunction}
 r_v(b)\leq a\quad\Longleftrightarrow\quad b\leq a*v.
\end{equation}
The operator $r_v$ is independent of the reduced expression for $v$,
is order-preserving, and satisfies $r_v(b)\leq b$.
\end{lemma}

\begin{proof}
We first prove that $d_s(b)\leq a$ if and only if $b\leq a*s$.

Suppose $as<a$, so that $a*s=a$. If $bs>b$, then $d_s(b)=b$
and the two inequalities coincide. If $bs<b$, then $d_s(b)=bs$,
and the lifting property gives $bs\leq a$ if and only if
$b\leq a$.

Now suppose $as>a$, so that $a*s=as$. If $bs>b$, then
$d_s(b)=b$, and the lifting property gives $b\leq as$ if and
only if $b\leq a$. If $bs<b$, then $d_s(b)=bs$, and the same
property gives $b\leq as$ if and only if $bs\leq a$.

Starting with $r_v(b)\leq a$ and applying this equivalence
successively for $s_1,\ldots,s_d$ gives \eqref{eq:adjunction}.
Thus $r_v(b)$ is the least element of $\{a\in W:b\leq a*v\}$
and is independent of the reduced expression for $v$.

Each $d_s$ preserves order by the lifting property and satisfies
$d_s(b)\leq b$. Both properties are preserved under composition.
\end{proof}

To show that $r_v(b)$ belongs to $\D$, we use the following
factorization of $a*v$.

\begin{lemma}[{\cite[Section~2.1, (1)]{HeLam}}]\label{lem:factor}
For $a,v\in W$, there exists $u\in\D$ such that $u\leq a$ and $a*v=uv$.
\end{lemma}

\begin{proof}
We induct on $\ell(a)$. For $a=e$, take $u=e$. Otherwise write
$a=sa'$ with $s\in S$ and $\ell(a')=\ell(a)-1$. By induction,
$a'*v=uv$ for some $u\leq a'$ with $\ell(uv)=\ell(u)+\ell(v)$.
Associativity gives $a*v=s*(uv)$. If $suv<uv$, the same $u$
works for $a$. If $suv>uv$, then
\[
 \ell(u)+\ell(v)+1=\ell(suv)\leq\ell(su)+\ell(v)
 \leq\ell(u)+\ell(v)+1.
\]
Thus $\ell(suv)=\ell(su)+\ell(v)$, so $su\in\D$.
Moreover, $su=s*u\leq s*a'=a$.
\end{proof}

\begin{lemma}\label{lem:minimum}
For every $b\in W$, we have $r_v(b)\in\D$.
The facets of $P_v$ are the intervals $F_y=[y,yv]$ with $y\in\D$.
The facets containing $[a,b]\in P_v$ are indexed by
\begin{equation}\label{eq:containing}
 \{y\in\D:r_v(b)\leq y\leq a\}.
\end{equation}
The least such index is $r_v(b)$.
\end{lemma}

\begin{proof}
Let $r=r_v(b)$. By \eqref{eq:adjunction}, $b\leq r*v$.
Lemma~\ref{lem:factor} gives $r*v=uv$ with $u\leq r$ and
$u\in\D$. Since $b\leq u*v$, a second application of
\eqref{eq:adjunction} gives $r\leq u$. Hence $r=u\in\D$.

For $[a,b]\in P_v$, write $a*v=uv$ with $u\leq a$ and $u\in\D$.
Then $u\leq a\leq b\leq uv$, so $[a,b]\preceq F_u$. Each $F_u$
has dimension $d$. Since no element of $P_v$ has dimension
greater than $d$, these are exactly the maximal elements. For $y\in\D$,
\[
 [a,b]\preceq F_y
 \quad\Longleftrightarrow\quad y\leq a\text{ and }b\leq yv
 \quad\Longleftrightarrow\quad r_v(b)\leq y\leq a.
\]
Since $r_v(b)\in\D$ and $r_v(b)\leq a$ by \eqref{eq:adjunction},
$r_v(b)$ is the least index in \eqref{eq:containing}.
\end{proof}

The poset $P_v$ is a lower ideal in $\Pint$. Indeed, if
$[a,b]\in P_v$ and $a\leq c\leq f\leq b$, then
$f\leq b\leq a*v\leq c*v$.

Now let $[a,b]\preceq F_y$. By Lemma~\ref{lem:minimum}, the
first facet containing $[a,b]$ is $F_{r_v(b)}$. Thus $[a,b]$ is
old below $F_y$ if and only if $r_v(b)<y$. To find an old ridge
containing $[a,b]$, we will choose a facet index $x$ such that
$r_v(b)\leq x\cov y$.

\begin{lemma}\label{lem:chain}
If $r,y\in\D$ and $r<y$, then there is a saturated chain from
$r$ to $y$ all of whose elements lie in $\D$.
In particular, there is $x\in\D$ such that $r\leq x\cov y$.
\end{lemma}

\begin{proof}
By definition $\D=W/\{v\}$, so the assertion follows from
Proposition~\ref{prop:quotient-chains}.
\end{proof}

Let $A_y$ be the lower ideal of old faces below $F_y$.
We write $\downarrow R$ for the lower ideal
generated by $R$ in $P_v$, so
$\mathord\downarrow R=\{F\in P_v:F\preceq R\}$.
\begin{proposition}\label{prop:old}
The lower ideal of old faces below $F_y$ is given by
\begin{equation}\label{eq:old}
 A_y=\bigcup_{\substack{x\in\D,\ x\cov y\\y\leq xv}}
           \downarrow[y,xv].
\end{equation}
Each $[y,xv]$ in this union is a ridge below $F_y$.
\end{proposition}

\begin{proof}
Let $[a,b]$ be an old face below $F_y$. Then $r_v(b)<y$, so
Lemma~\ref{lem:chain} gives $x\in\D$ with $r_v(b)\leq x\cov y$.
Now \eqref{eq:adjunction}
gives $b\leq xv$, so $y\leq a\leq b\leq xv$ and
$[a,b]\preceq[y,xv]$. Since $x\cov y$ and $x,y\in\D$,
a reduced expression for $xv$ occurs as a subword of one
for $yv$. It follows that $xv<yv$. Moreover,
\[
 \ell(xv)-\ell(y)=\ell(x)+d-\ell(y)=d-1.
\]
Hence $[y,xv]\cov F_y$.

Conversely, each ridge on the right-hand side of \eqref{eq:old}
lies below $F_x$. Since $x<y$, the facet $F_x$ precedes $F_y$,
so every face below the ridge is old.
\end{proof}

\begin{example}
Let $W=S_3$, $s_1=(12)$, $s_2=(23)$, and $v=s_1s_2$.
Write $w_0=s_2s_1s_2$ for the longest element. Then
$\D=\{e,s_2\}$, so the two facets, in order, are
\[
 F_e=[e,v]\qquad\text{and}\qquad F_{s_2}=[s_2,w_0].
\]
Consider the ridge $R=[s_2,v]$ of $F_{s_2}$. Since
\[
 r_v(v)=d_{s_1}(d_{s_2}(v))=d_{s_1}(s_1)=e,
\]
the first facet containing $R$ is $F_e$. In fact, a face lies
below both facets if and only if it lies below $R$. Thus
$A_e=\varnothing$ and
$A_{s_2}=\mathord\downarrow R=\{R,[s_2,s_2],[v,v]\}$.
\end{example}

\section{Proof of Theorem~\ref{thm:EL}}\label{sec:global}
We keep Williams's labels on the edges from facets to ridges.
We choose the label on the edge entering $F_y$ so that
$\hone\dcov F_y\dcov R$ has a descent exactly when $R$ is old
below $F_y$.
The next lemma gives a criterion for old ridges in terms of the
reflection $(yv)^{-1}q$.

\begin{lemma}\label{lem:detect}
Let $y\in\D$, let $z=yv$, and suppose $y\leq q\cov z$.
The following conditions are equivalent.
\begin{enumerate}
 \item The ridge $[y,q]$ below $F_y$ is old.
 \item We have $q=xv$ for some $x\in\D$ with $x\cov y$.
 \item The reflection $z^{-1}q$ lies outside $\TR$.
\end{enumerate}

\end{lemma}

\begin{proof}
Proposition~\ref{prop:old} gives the equivalence
$(1)\Longleftrightarrow(2)$.

Choose reduced expressions $y=s_1\cdots s_j$ and
$v=s_{j+1}\cdots s_m$, where $j=\ell(y)$.
Since $y\in\D$, their concatenation $z=s_1\cdots s_m$ is
reduced. The reflection associated with deleting the letter in
position $i$ is
\[
 (s_{i+1}\cdots s_m)^{-1}s_i(s_{i+1}\cdots s_m).
\]
These reflections are distinct by \cite[Corollary~1.4.4]{BB}
applied to $z^{-1}$. The last $m-j$ positions, those in the
expression for $v$, account for all of $\TR$.

Since $q\cov z$, deleting one letter from our expression for $z$
gives a reduced expression for $q$. The reflection $z^{-1}q$
determines the position of this letter. Thus $z^{-1}q$ lies outside
$\TR$ precisely when the deletion occurs among the first $j$ letters.
In this case the remaining letters of the expression for $y$ form
a reduced expression for some $x\cov y$. The suffix for $v$ is
intact, so $q=xv$ with $x\in\D$. Conversely, if $q=xv$ as in~(2),
the subword property gives a reduced expression for $x$ by deleting
one letter from the chosen expression for $y$. Deleting that same
letter in the expression for $z$ gives $q$, proving~(3).
\end{proof}

For the full interval $[\hzero,\hone]$, we shall need to know which
facets have no old ridges. There is one such facet for each coset of
$W_J$.
\begin{lemma}\label{lem:cosets}
For every $[a,b]\in P_v$, the endpoints $a$ and $b$
lie in the same coset of $W_J$.
\end{lemma}

\begin{proof}
For each $y\in\D$, the endpoints of $F_y$ have the same
parabolic projection, since $v\in W_J$. As $\pi_J$ preserves
order, it is constant on $F_y$. The assertion follows from
Lemma~\ref{lem:minimum}, since every $[a,b]\in P_v$ lies below
some $F_y$.
\end{proof}

Thus the subposets $\Pk$ partition $P_v$, and elements in
distinct parts are incomparable.
\begin{lemma}\label{lem:first-facet}
Fix $C=kW_J$ with $k\in W^J$.
Then $k\in\D$, and $F_k$ is the first among the facets $F_y$
with $y\in C\cap\D$.
Moreover,
\begin{equation*}
 A_k=\varnothing,
 \qquad
 A_y\ne\varnothing\quad(y\in\D\cap C,\ y\ne k).
\end{equation*}
\end{lemma}

\begin{proof}
For $k\in W^J$, the product $ku$ is length-additive for all
$u\in W_J$. Hence $k\in\D$. Since $k\leq y$ for every $y\in C$,
the first facet with index in $C$ is $F_k$. By
Lemma~\ref{lem:cosets}, every facet sharing a face with $F_k$
also has its index in $C$. Thus $A_k=\varnothing$.

If $y\in C\cap \D$ and $y\neq k$, then $y$ has a right descent
in $J$. If $r_v(y)=y$, every step $d_{s_i}$ would leave $y$
unchanged. Since $J=\supp(v)$, this would rule out any right
descent in $J$, a contradiction. Hence $r_v(y)<y$.
By Lemma~\ref{lem:minimum}, the rank-one element $[y,y]$ also
lies below $F_{r_v(y)}$. This facet occurs earlier, so
$A_y\ne\varnothing$.
\end{proof}

By Lemma~\ref{lem:first-facet}, each facet of $\Pk$ after the first
shares a face with an earlier one. Hence all the facets of $\Pk$
belong to the same connected component. Every face lies below a
facet, so the subposets $\Pk$ are precisely the connected components
of $P_v$.

Each $\Pk$ is a lower ideal of $\Pint$, and its facets all
have dimension $d$. Thus $\Phat$ is graded with rank function
\[
 \rk(\hzero)=0,\qquad
 \rk([a,b])=\ell(b)-\ell(a)+1,\qquad
 \rk(\hone)=d+2.
\]
In $\Phat$ we continue to call the elements covered by $\hone$
\emph{facets}.

Fix $C=kW_J$ with $k\in W^J$ and choose a reflection order
$\prec$ as in Lemma~\ref{lem:cut}. List the elements of
$\D\cap C$ as $y_1,\ldots,y_m$ in the order fixed in
Section~\ref{sec:old}. By Lemma~\ref{lem:first-facet}, $y_1=k$.
We label the downward covers of $\Phat$ by
\begin{equation}\label{eq:EL-labels}
\begin{aligned}
 \lambda\bigl([a,b]\dcov[a,q]\bigr)&=(1,b^{-1}q),
      && a\leq q\cov b,\\
 \lambda\bigl([a,b]\dcov[p,b]\bigr)&=(2,p^{-1}a),
      && a\cov p\leq b,\\
 \lambda\bigl([a,a]\dcov\hzero\bigr)&=\star,\\
 \lambda\bigl(\hone\dcov F_{y_i}\bigr)&=\eta_i
      &&(1\leq i\leq m).
\end{aligned}
\end{equation}
For the labels of the form $(1,t)$, we write
\[
 \Lambda_-=\{(1,t):t\in T\setminus\TR\},\qquad
 \Lambda_+=\{(1,t):t\in\TR\}.
\]
We order the labels by
\begin{equation}\label{eq:alphabet}
 \Lambda_- <\eta_1<\cdots<\eta_m<\Lambda_+<\star
 <\{(2,t):t\in T\},
\end{equation}
with the reflections in each block ordered by $\prec$.
Up to a change of notation, the first three lines of
\eqref{eq:EL-labels} give Williams's labeling for the full flag
variety \cite[Definition~6.5]{Williams}. By Proposition~\ref{prop:old}
and Lemma~\ref{lem:detect}, the label of $F_y\dcov R$ belongs to
$\Lambda_-$ exactly when $R$ is old below $F_y$.

\begin{figure}[htbp]
\centering
\begin{tikzpicture}[x=1cm,y=1cm,inner sep=2pt]
  \coordinate (top) at (0,1.08);
  \coordinate (leftfacet) at (-1.95,0);
  \coordinate (rightfacet) at (1.95,0);
  \coordinate (ridge) at (0,-1.08);
  \draw[line width=1pt] (top) -- node[above left] {$\eta_1$}
    (leftfacet) -- node[below left] {$(2,s_2)$} (ridge);
  \draw (top) -- node[above right] {$\eta_2$}
    (rightfacet) -- node[below right] {$(1,s_1)$} (ridge);
  \foreach \pt in {top,leftfacet,rightfacet,ridge}
    \fill (\pt) circle (1.55pt);
  \node[above=2pt] at (top) {$\hone$};
  \node[left=3pt] at (leftfacet) {$F_e$};
  \node[right=3pt] at (rightfacet) {$F_{s_2}$};
  \node[below=2pt] at (ridge) {$R$};
\end{tikzpicture}
\caption{The interval $[R,\hone]$ with the increasing chain in bold.}
\label{fig:diamond}
\end{figure}
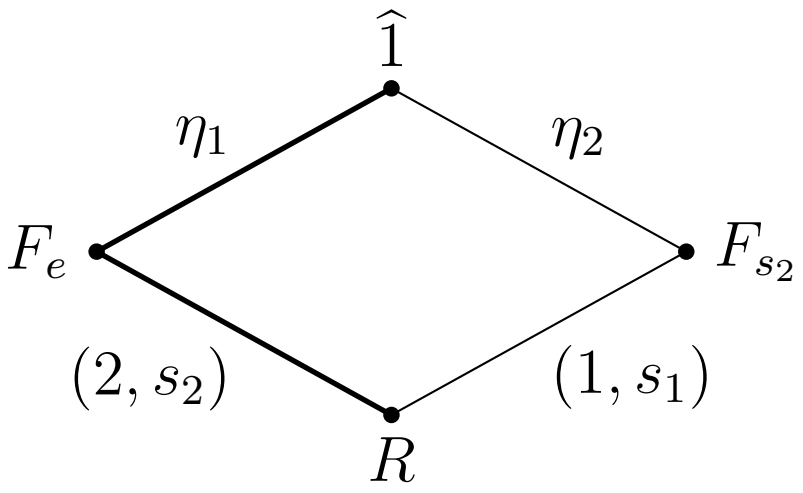

To illustrate \eqref{eq:alphabet}, consider again the ridge
$R=[s_2,v]$ in the example of Section~\ref{sec:old}.
Figure~\ref{fig:diamond} shows the two saturated chains from
$\hone$ to $R$. The chain through $F_e$ is increasing since
$\eta_1<(2,s_2)$. Since $w_0^{-1}v=s_1$ lies outside
$\TR=\{s_2,w_0\}$, we have $(1,s_1)\in\Lambda_-$. Hence
$\eta_2>(1,s_1)$, giving a descent at $F_{s_2}$.

\begin{proof}[Proof of Theorem~\ref{thm:EL}]
On intervals not containing $\hone$, \eqref{eq:EL-labels} is an
EL-labeling by \cite[Theorem~1.2]{Williams}. We describe the
increasing chains in these intervals, since we shall need their
first labels in Cases~3 and~4.

\smallskip
\noindent\textbf{Case 1.}
\emph{Intervals $[G,F]$ with $G=[c,f]$ and $F=[a,b]$.}
A cover with label $(i,t)$ is of Type~$i$ for $i=1,2$.
For $a\cov p$, we have $p^{-1}a=a^{-1}p$ since $a^{-1}p$ is a reflection.
The elements of $[G,F]$ are the intervals $[u,w]$ satisfying
\[
 a\leq u\leq c\leq f\leq w\leq b.
\]
Thus $[G,F]\cong[a,c]^{\op}\times[f,b]$. Every Type~1 label
precedes every Type~2 label, so an increasing chain must first
lower the right endpoint from $b$ to $f$ and then raise the left
endpoint from $a$ to $c$. By Proposition~\ref{prop:bruhat-chains}
there is a unique increasing Bruhat chain from $b$ down to $f$
and one from $a$ up to $c$. Following them in this order gives
the unique increasing chain from $F$ to $G$.

The lexicographically first chain changes the endpoints in the
same order, since a Type~1 cover is available as long as the right
endpoint exceeds $f$. In each factor it follows the increasing
chain by Proposition~\ref{prop:bruhat-chains}.

\smallskip
\noindent\textbf{Case 2.}
\emph{Intervals $[\hzero,F]$ with $F=[a,b]$.}
Every maximal chain ends with the label $\star$. Since every
Type~2 label exceeds $\star$, the left endpoint of an increasing
chain must stay fixed at $a$. The right endpoint then follows the
unique increasing Bruhat chain from $b$ down to $a$ given by
Proposition~\ref{prop:bruhat-chains}. All Type~1 labels precede
$\star$, so the final step $[a,a]\dcov\hzero$ introduces no descent.

As in Case~1, the lexicographically first chain takes a Type~1
step whenever possible. Until the chain reaches $[a,a]$, its right
endpoint follows the lexicographically first Bruhat chain from $b$
to $a$. This chain is increasing by Proposition~\ref{prop:bruhat-chains}.

\smallskip
In an interval with top $\hone$, Cases~1 and~2 give a unique
increasing chain from each facet to the bottom of the interval.
As in Figure~\ref{fig:diamond}, it remains to check for a descent at the facet.

\smallskip
\noindent\textbf{Case 3.}
\emph{Intervals $[G,\hone]$ with $G=[a,b]\in\Pk$.}
Put $r=r_v(b)$. By Lemma~\ref{lem:minimum},
\[
 G\preceq F_y
 \quad\Longleftrightarrow\quad
 y\in\D\ \text{ and }\ r\leq y\leq a.
\]
The first facet containing $G$ is therefore $F_r$. If $G=F_r$,
the interval consists of a single edge. Assume $G\ne F_r$.

No old ridge below $F_r$ can contain $G$, since an earlier facet
would then contain $G$ as well. Thus the first label on any
saturated chain from $F_r$ to $G$ lies in $\Lambda_+$ or is of
Type~2. In either case it exceeds every $\eta_i$ by
\eqref{eq:alphabet}. We may therefore start with $\hone\dcov F_r$
and continue along the unique increasing chain from $F_r$ to $G$
given by Case~1.

Consider any other facet $F_y$ containing $G$. Since $r<y$, the
face $G$ is old below $F_y$. By Proposition~\ref{prop:old} there
is an old ridge $R\cov F_y$ with $G\preceq R$. A saturated chain
from $F_y$ to $G$ through $R$ starts with a label in $\Lambda_-$.
Since $\Lambda_-$ is an initial segment of the label order, the
least possible first label also lies in $\Lambda_-$. By Case~1
the unique increasing chain from $F_y$ to $G$ starts with this
least label. This first label is smaller than that of $\hone\dcov F_y$.
Hence no increasing chain from $\hone$ to $G$ passes through $F_y$.

Thus the unique increasing chain from $\hone$ to $G$ passes through
$F_r$. Since $r\leq y$ for every facet $F_y$ containing $G$, the edge
$\hone\dcov F_r$ has the least possible initial label. The rest
of the chain is lexicographically first by Case~1.

\smallskip
\noindent\textbf{Case 4.}
\emph{The full interval $[\hzero,\hone]$.}
By Lemma~\ref{lem:first-facet}, $F_{y_1}$ has no old ridge.
Every downward edge from $F_{y_1}$ therefore has label greater
than $\eta_1$ by \eqref{eq:alphabet}. When $d=0$, the only such
edge is $F_{y_1}\dcov\hzero$, with label $\star$. In either case
we can start with $\hone\dcov F_{y_1}$ and follow the increasing
chain of Case~2 down to $\hzero$.

For $i>1$, Lemma~\ref{lem:first-facet} and Proposition~\ref{prop:old}
give an old ridge below $F_{y_i}$. As in Case~3, the least possible
first label on a saturated chain from $F_{y_i}$ to $\hzero$ lies
in $\Lambda_-$. By Case~2 the increasing chain from $F_{y_i}$ to
$\hzero$ starts with this label, which is smaller than $\eta_i$.

Thus the only increasing chain passes through $F_{y_1}$. Its first
label $\eta_1$ is the least possible, and the rest of the chain
is lexicographically first by Case~2.
\end{proof}

\section{Proof of Corollary~\ref{cor:coface}}\label{sec:topology}
Following \cite[Remark~2.16]{KSS}, we restrict the regular CW
decomposition of the totally nonnegative flag variety
\cite[Theorem~1.1]{GKL} to the lower ideal $P_v\subseteq\Pint$.
We use shellability to show that the resulting complex is a
manifold with possibly empty boundary. We then identify its
boundary cells and apply Stanley's formula.

\begin{proposition}[{\cite[Remark~2.16]{KSS}}]
\label{prop:regular-CW}
The poset $P_v$ is the face poset of a finite regular CW complex
in which the cell indexed by $[a,b]$ has dimension $\ell(b)-\ell(a)$.
\end{proposition}
For a finite regular CW complex $\Gamma$, write $|\Gamma|$ for
its underlying space and $\mathcal F(\Gamma)$ for the poset of
its nonempty cells, ordered by inclusion of their closures.
We use the following special case of Stanley's formula.

\begin{proposition}[{\cite[Proposition~3.8.9]{Sta97}}]
\label{prop:stanley-mobius}
Let $\Gamma$ be a finite regular CW complex such that $|\Gamma|$
is a $d$-dimensional manifold with possibly empty boundary.
Put $P=\mathcal F(\Gamma)$ and
$\widehat P=P\sqcup\{\hzero,\hone\}$.
For each $F\in P$, the M\"obius function of $\widehat P$ satisfies
\[
 \mu_{\widehat P}(F,\hone)=
 \begin{cases}
 0,&\text{if }F\text{ lies in }\partial|\Gamma|,\\
 (-1)^{d+1-\dim F},&\text{otherwise}.
 \end{cases}
\]
\end{proposition}

\begin{lemma}[{\cite[Lemma~2.13]{KSS}}]\label{lem:ridge-bound}
If $d>0$, then each element of $P_v$ of dimension $d-1$ lies
in one or two facets.
\end{lemma}

\begin{lemma}\label{lem:incidence}
Suppose $d>0$. Every panel of $\Delta(P_v)$ belongs to at most
two facets. If its omitted rank is not maximal, it belongs to
exactly two facets.
\end{lemma}

\begin{proof}
A panel is obtained by deleting one element from a maximal chain.
If the deleted element has maximal rank, the remaining chain
ends at a ridge. Its completions correspond to the facets of
$P_v$ containing that ridge, so there are at most two by
Lemma~\ref{lem:ridge-bound}. If any other rank is missing,
Proposition~\ref{prop:interval-thin} gives exactly two completions,
both in $P_v$ since it is a lower ideal of $\Pint$.
\end{proof}

\begin{theorem}\label{thm:CW-barycentric}
Let $K$ be a finite regular CW complex. Then
$\Delta(\mathcal F(K))$ is a barycentric subdivision of $K$.
For each lower ideal $E\subseteq\mathcal F(K)$, this subdivision
restricts to a barycentric subdivision $\Delta(E)$ of the
subcomplex consisting of the cells indexed by $E$.
\end{theorem}

\begin{proof}
For the first assertion, see \cite[Remark~2.11]{Hersh}.
Since $E$ is a lower ideal, the cells it indexes form a subcomplex.
The simplices of its barycentric subdivision are precisely the
chains in $E$.
\end{proof}

\begin{proposition}\label{prop:boundary}
Suppose $d>0$ and let $E$ be the lower ideal of exterior faces of
$P_v$. Then $|\Delta(P_v)|$ is a $d$-manifold with possibly empty
boundary, and
\[
 \partial\Delta(P_v)=\Delta(E).
\]
\end{proposition}

\begin{proof}
By Lemmas~\ref{lem:cosets} and~\ref{lem:first-facet}, the complexes
$\Delta(\Pk)$ are the connected components of $\Delta(P_v)$.
Each is pure of dimension $d$ and shellable by
Theorems~\ref{thm:EL} and~\ref{thm:lexicographic-shelling}.
By Lemma~\ref{lem:incidence}, every panel belongs to at most two
facets. Lemma~\ref{lem:classical} therefore shows that each component
is a PL $d$-ball or a PL $d$-sphere. Hence $|\Delta(P_v)|$ is a
$d$-manifold with possibly empty boundary.

The boundary subcomplex is generated by the exposed panels.
By Lemma~\ref{lem:incidence}, a panel is exposed precisely when
it omits the top rank and its largest vertex is an exterior ridge.

Let $F$ be the largest element of a nonempty chain in $E$.
There is an exterior ridge $R$ with $F\preceq R$. Extending
the chain to a maximal chain in $\mathord\downarrow R$ gives an exposed
panel, so $\Delta(E)\subseteq\partial\Delta(P_v)$.
Conversely, each nonempty simplex of the boundary is a face of an
exposed panel, all of whose vertices lie in $E$.
Hence $\partial\Delta(P_v)\subseteq\Delta(E)$.
\end{proof}

\begin{proof}[Proof of Corollary~\ref{cor:coface}]
If $d=0$, every face is a facet and hence has coefficient $1$.
We may therefore assume $d>0$.

Choose a finite regular CW complex $\Gamma$ with face poset
$P_v$ as in Proposition~\ref{prop:regular-CW}. By
Theorem~\ref{thm:CW-barycentric} and Proposition~\ref{prop:boundary},
$|\Gamma|$ is a $d$-manifold with possibly empty boundary.
Let $E$ be the lower ideal of exterior faces of $P_v$ and
$\Gamma_E$ the corresponding subcomplex of $\Gamma$.
Its barycentric subdivision is $\Delta(E)=\partial\Delta(P_v)$.
Hence
\[
 \partial|\Gamma|=|\Gamma_E|.
\]
Thus a cell of $\Gamma$ lies on the boundary if and only if its
index is exterior.

\begin{samepage}
Put $\widehat P_v=P_v\sqcup\{\hzero,\hone\}$. For $F\in P_v$,
the M\"obius recurrence gives
\[
 \sum_{\substack{B\in P_v\\ F\preceq B}}
    \mu_{\widehat P_v}(B,\hone)
 =-\mu_{\widehat P_v}(\hone,\hone)=-1.
\]
Comparing this identity with the defining relation for the
coface coefficients, we obtain
$\widetilde\mu_{P_v}(F)=-\mu_{\widehat P_v}(F,\hone)$.
Proposition~\ref{prop:stanley-mobius} now gives
\[
 \widetilde\mu_{P_v}(F)=
 \begin{cases}
 0,&\text{if }F\text{ is exterior},\\
 (-1)^{d-\dim F},&\text{if }F\text{ is interior}.
 \end{cases}
 \qedhere
\]
\end{samepage}
\end{proof}

We conclude by revisiting the example from Section~\ref{sec:old}.
Since $F_e$ and $F_{s_2}$ meet along $R=[s_2,v]$, the only
interior ridge is $R$. Its two vertices $[s_2,s_2]$ and $[v,v]$
lie below the exterior ridges $[s_2,s_2s_1]$ and $[s_1,v]$,
respectively. Thus the only interior faces are $F_e$, $F_{s_2}$,
and $R$. By Corollary~\ref{cor:coface},
\[
 \widetilde\mu_{P_v}(F_e)=\widetilde\mu_{P_v}(F_{s_2})=1,
 \qquad \widetilde\mu_{P_v}(R)=-1.
\]
Taking $w=v^{-1}=s_2s_1$ in Corollary~\ref{cor:K}, we obtain
\[
 [\mathcal Y_{s_2s_1}(g)]
 =[X_e^{s_1s_2}]+[X_{s_2}^{w_0}]-[X_{s_2}^{s_1s_2}].
\]

\subsection*{Acknowledgments}
Zhuowei Lin and Jiaji Liu were supported by the National Natural
Science Foundation of China (No.~12371329) and the Fundamental Research
Funds for the Central Universities (No.~63263094).
Sophie C.C. Sun was supported by the Natural Science Foundation of
Tianjin Municipality (Grant No.~25JCQNJC00250) and the National Natural
Science Foundation of China (Grant No.~12001398).

\subsection*{AI statement}
The results emerged from extensive discussions between the authors and
various versions of ChatGPT (GPT-5.6 Sol and GPT-6 Astra), beginning in
August 2026. Both the authors and the AI contributed essential ideas to
the development of the proofs. The authors have carefully reviewed,
understood, and rewritten all the arguments and assume full responsibility
for the contents of this paper.

\end{document}